\documentclass[12pt,psfig,reqno]{amsart}
\usepackage{}
\usepackage{mathrsfs}
\usepackage{txfonts}
\usepackage{cite}
\usepackage{amsmath}
\usepackage{bbm}
\usepackage{amssymb}
\usepackage{amsfonts}
\usepackage{amscd}
\usepackage{amssymb,amsfonts,latexsym,enumerate}
\usepackage{latexsym,amsmath,amssymb,amsthm,amsfonts,arydshln,enumerate,graphicx}
\usepackage{graphics,verbatim}
\usepackage{graphicx}
\usepackage{chngcntr}
\counterwithin{figure}{section}

\usepackage[usenames]{color} 
\usepackage[usenames]{color} 
\usepackage[
	colorlinks=true,
	linkcolor=cyan,
	anchorcolor=cyan,
	citecolor=cyan,
	urlcolor=black
]{hyperref}
\usepackage{tikz}
\usepackage{multirow}
\usepackage{subfigure}
\usepackage{diagbox}

\usetikzlibrary{shapes,snakes}

\makeatletter
\@namedef{subjclassname@2020}{\textup{2020} Mathematics Subject Classification}
\makeatother

\makeatletter

 \numberwithin{equation}{section}
\numberwithin{equation}{section}

\numberwithin{equation}{section}

\theoremstyle{plain}
\newtheorem{theo}{Theorem}[section]
\newtheorem{lem}[theo]{Lemma}
\newtheorem{prop}[theo]{Proposition}
\newtheorem{coro}[theo]{Corollary}

\theoremstyle{definition}

\newtheorem{exam}[theo]{Example}
\newtheorem{rem}[theo]{Remark}

\numberwithin{equation}{section}

\begin{document}
\title[ Spectrality of self-similar measures with five-element integer digit sets ]{ Spectrality of self-similar measures with five-element integer digit sets }
\author{Si Chen, Min-wei Tang, Dan-tao Yang$^{\ast}$}
\address{Si Chen, School of Mathematics and Statistics and Hunan Provincial University Key Laboratory for Big Data Analysis and Application, Hunan First Normal University, Changsha 410205, China}
\email{csjl0432@163.com}
\address{Key Laboratory of High Performance Computing and Stochastic Information Processing (Ministry of Education of China), College of Mathematics and Statistics, Hunan Normal University, Changsha, Hunan 410081, P.R. China}
\email{tmw33@163.com}
\address{Key Laboratory of High Performance Computing and Stochastic Information Processing (Ministry of Education of China), College of Mathematics and Statistics, Hunan Normal University, Changsha, Hunan 410081, P.R. China}
\email{yangdantao07@126.com}

\thanks{ This work was supported by Hunan Provincial Natural Science Foundation of China(Nos. 2024JJ3023, 2026JJ90109 and 2026JJ50357).\\
	$^*$Corresponding author.}

\begin{abstract}
	Let $b\geq 2$ be an integer and let
	$D\subset\mathbb Z$ be a five-element digit set.
	In this paper, we establish a complete
	characterization of the spectrality of the
	associated self-similar measure $\mu_{b,D}$.
	We prove that $\mu_{b,D}$ is spectral if and
	only if $5\mid b$ and the normalized digit set
	forms a complete residue system modulo $5$.
	We also give a necessary condition for the self-similar measure \(\mu_{b,D}\) with a general integer digit set to be spectral. Finally, we provide
	examples illustrating the spectral and
	nonspectral cases, including digit sets whose
	mask functions have irrational zeros.
\end{abstract}

\maketitle
\tableofcontents

\section{Introduction}
Let $\mu$ be a compactly supported Borel probability measure on
$\mathbb R$. For $\lambda\in\mathbb R$, write
$e_\lambda(x)=e^{2\pi i\lambda x}$, and, for a countable set
$\Lambda\subset\mathbb R$, put
$E(\Lambda)=\{e_\lambda:\lambda\in\Lambda\}$.
The measure $\mu$ is called a \emph{spectral measure} if $E(\Lambda)$
forms an orthonormal basis of $L^2(\mu)$ for some $\Lambda$; in this
case, $\Lambda$ is a \emph{spectrum} of $\mu$ and $(\mu,\Lambda)$ is a
\emph{spectral pair}.
The study of spectral measures is closely
related to Fuglede's spectral-set problem
\cite{Fuglede1974}.
Jorgensen and Pedersen \cite{JP}
constructed an exponential orthonormal
basis for the middle-fourth Cantor measure,
initiating the study of spectral
self-similar measures; see also
\cite{Strichartz2000,LabaWang,DutkayHanJorgensen}.
Since spectrality of self-affine measures
requires equal probability weights
\cite{DengChen}, we consider only the
equally weighted setting.
Let $b\ge2$ be an integer and let
$D\subset\mathbb Z$ be a finite digit set
with $\#D\ge2$.
Consider the iterated function system
\[
	\tau_d(x)=\frac{x+d}{b},
	\qquad d\in D.
\]
By Hutchinson's theorem
\cite{Hutchinson1981}, there exists a
unique compact attractor $T(b,D)$
satisfying
\begin{equation}\label{eq:attractor}
	T(b,D)
	=
	\bigcup_{d\in D}\tau_d(T(b,D))
	=
	\left\{
	\sum_{j=1}^{\infty}\frac{d_j}{b^j}:
	d_j\in D,\ j\geq1
	\right\}.
\end{equation}
The associated equally weighted
self-similar measure $\mu_{b,D}$
is the unique Borel probability measure
satisfying
\begin{equation}\label{eq:self-similar-identity}
	\mu_{b,D}
	=\frac{1}{\#D}\sum_{d\in D}
	\mu_{b,D}\circ\tau_d^{-1},
\end{equation}
and $\operatorname{supp}\mu_{b,D}=T(b,D)$.
For a nonempty finite set $A\subset\mathbb R$, let
$\delta_A=\frac{1}{\#A}\sum\limits_{a\in A}\delta_a$
denote the uniform discrete probability measure on $A$, where
$\delta_a$ is the Dirac measure at $a$.
Then $\mu_{b,D}$ admits the infinite convolution representation
\begin{equation}\label{eq:self-similar-convolution}
	\mu_{b,D}
	=\delta_{b^{-1}D}*\delta_{b^{-2}D}*\cdots,
\end{equation}
where $*$ denotes convolution and the infinite convolution
is understood in the sense of weak convergence.

The two-digit case, which corresponds to Bernoulli convolutions,
provides the starting point for the classification of spectral
self-similar measures.
Jorgensen and Pedersen \cite{JP} constructed spectra for
Bernoulli convolutions with contraction ratios
$\frac{1}{2k}$, $k\in\mathbb N$.
Hu and Lau \cite{HuLau2008} characterized those admitting
infinitely many mutually orthogonal exponentials, while
Dai \cite{Dai2012} subsequently established a complete
characterization of spectral Bernoulli convolutions.
In particular, if $b\ge2$ is an integer and $\#D=2$,
then $\mu_{b,D}$ is spectral if and only if $2\mid b$.
For the consecutive digit set $D_N=\{0,1,\ldots,N-1\}$,
$N\ge2$, Dai, He and Lai \cite{DaiHeLai2013} studied
the existence and structure of orthogonal exponential
families for integer dilations.
Dai, He and Lau \cite{DaiHeLau2014} subsequently obtained
a complete classification for real contraction ratios.
In our notation, with $b=\frac{1}{\rho}>1$,
$\mu_{b,D_N}$ is spectral if and only if $b\in N\mathbb N$.
For related results on the spectrality of Moran measures,
see \cite{AnHe2014,AnFuLai2019,DengLi2022,AnLiZhang,
	DengHeLiYe2024}.
Further results on infinite convolutions and planar
self-affine measures can be found in
\cite{AnHeLau2015,FuWen2017,FuHeWen2018,FuTang2024}
and \cite{ChenLiuWang2023}, respectively.

An important tool in the construction of spectral measures
is the Hadamard condition.
Let $D,C\subset\mathbb R$ be finite sets with
$\#D=\#C=N\ge2$.
We call $(b,D,C)$ a \emph{Hadamard triple}
(or $(b^{-1}D,C)$ a \emph{compatible pair})
if the matrix
\begin{equation}\label{eq:hadamard-matrix}
	H_{b,D,C}
	=\frac{1}{\sqrt{N}}
	\left[e^{2\pi i dc/b}\right]_{d\in D,c\in C}
\end{equation}
is unitary, i.e.,
$H_{b,D,C}^*H_{b,D,C}=I_N$.
For $D\subset\mathbb Z$ and an integer $b\ge2$,
we call such a triple \emph{integer} if
$C\subset\mathbb Z$ and \emph{rational} if
$C\subset\mathbb Q$.
Constructions based on integer Hadamard triples
provide important sufficient conditions for
spectrality \cite{LabaWang,DHL}.
For necessary conditions, the Fourier zero set of the measure,
determined by the mask function $m_D(\xi)=\frac{1}{\#D}\sum\limits_{d\in D}e^{-2\pi i d\xi},$ plays a central role.
A particular difficulty in the five-digit case arises
from the possible presence of irrational mask zeros.
For example, as observed by An, He and Lai
\cite[Example~5.2]{AnHeLai}, the mask function associated
with $D=\{0,1,3,5,6\}$ has irrational zeros but no rational
zeros.
This raises the question of whether spectrality forces
the existence of a rational mask zero.

In this paper, we characterize the spectrality of
$\mu_{b,D}$ for every five-element digit set
$D\subset\mathbb Z$ and every integer $b\ge2$.
For any $a\in\mathbb R\setminus\{0\}$ and $c\in\mathbb R$,
$\mu_{b,D}$ is spectral with spectrum $\Lambda$
if and only if $\mu_{b,aD+c}$ is spectral with
spectrum $a^{-1}\Lambda$
(see \cite[Proof of Theorem~1.2]{LabaWang}
and \cite[Corollary~3.4]{DJ2009}).
Thus, without loss of generality, we may assume that
\begin{equation}\label{eq:normalized-properties}
	0\in D\subset\mathbb N_0,
	\qquad
	\gcd(D)=1,
	\qquad
	\#D=5.
\end{equation}
For a finite set $L\subset\mathbb R$
containing $0$, define
\begin{equation}\label{eq:finite-expansions}
	\Lambda(b,L)
	=\bigcup_{n=1}^{\infty}
	\left\{
	\sum_{j=0}^{n-1}b^j\ell_j:
	\ell_j\in L
	\right\}.
\end{equation}
We have the following result.

\begin{theo}\label{thm:main}
	Let $b\ge2$ be an integer,and let $D$ satisfy
	\eqref{eq:normalized-properties}.
	Then $\mu_{b,D}$ is spectral if and only if
	$5\mid b$ and $D$ is a complete residue system
	modulo $5\mathbb Z$.
	Moreover, whenever these conditions hold,
	$\Lambda(b,L)$ is a spectrum of $\mu_{b,D}$, where
	$
		L=\frac{b}{5}\{-2,-1,0,1,2\}.
	$
\end{theo}

The sufficiency follows from an explicit Hadamard construction. The main difficulty lies in proving necessity when the mask has irrational zeros. In proving the necessity part, we derived a general result concerning arbitrary digit sets of numbers, as follows.
\begin{theo}\label{lem:nonempty-rational-zero}
	Let $b\ge2$ be an integer, and let $D\subset\mathbb Z$ be a finite digit set
	with $\#D\ge2$.
	If the mask function $m_D$ has no rational zeros, then every $\mu_{b,D}$-orthogonal set is finite. In particular, $\mu_{b,D}$ is spectral, then the mask function $m_D$ has rational zeros.
\end{theo}

The remainder of this paper is organized as follows. Section 2 introduces the preliminaries. Section 3 investigates the structure of real mask zeros, with particular emphasis on the cyclotomic characterization of rational zeros. Section 4 establishes a rescaled Parseval identity and a Ramsey-theoretic decomposition of orthogonal frequency sets, leading to a prime-adic counting bound for spectrality and prove Theorem \ref{lem:nonempty-rational-zero}. Section 5 proves the main classification theorem and presents its consequences for rational Hadamard triples and translational tiling, together with illustrative examples.

\section{Preliminaries}

\subsection{Preliminaries of self-affine measure.}

Let $\mu$ be a compactly supported Borel probability measure
on $\mathbb R$. As usual, its Fourier transform is defined by
$$
	\widehat{\mu}(\xi)
	=\int_{\mathbb R}e^{-2\pi i\xi x}\,d\mu(x),
	\qquad \xi\in\mathbb R.
$$
For a function $f:\mathbb R\to\mathbb C$, denote its
zero set by
$\mathcal Z(f)=\{\xi\in\mathbb R:f(\xi)=0\}$.
Let $\Lambda\subset\mathbb R$ be a nonempty countable set.
Since $\mu$ is a probability measure, we have
$\|e_\lambda\|_{L^2(\mu)}=1$ for every $\lambda\in\mathbb R$.
Moreover, for any distinct $\lambda,\lambda'\in\Lambda$,
$
	\langle e_\lambda,e_{\lambda'}\rangle_{L^2(\mu)}
	=\int_{\mathbb R}e^{2\pi i(\lambda-\lambda')x}\,d\mu(x)
	=\widehat{\mu}(\lambda'-\lambda).
$
Therefore, $E(\Lambda)=\{e_\lambda:\lambda\in\Lambda\}$ is an orthonormal family in
$L^2(\mu)$ if and only if
\begin{equation}\label{eq:orthogonality}
	(\Lambda-\Lambda)\setminus\{0\}
	\subseteq\mathcal Z(\widehat{\mu}).
\end{equation}
In this case, $\Lambda$ is called an \emph{orthogonal set}
(or a \emph{bi-zero set}) for $\mu$.
Since translating $\Lambda$ does not affect the
orthogonality or completeness of $E(\Lambda)$,
we may assume that $0\in\Lambda$ whenever convenient.
Consequently,
$
	\Lambda\setminus\{0\}
	\subseteq(\Lambda-\Lambda)\setminus\{0\}
	\subseteq\mathcal Z(\widehat{\mu}).
$
By the self-similar identity
\eqref{eq:self-similar-identity} and the infinite
convolution representation
\eqref{eq:self-similar-convolution}, we obtain
\begin{equation}\label{eq:Fourier}
	\begin{aligned}
		\widehat{\mu_{b,D}}(\xi)
		=m_D\left(\frac{\xi}{b}\right)
		\widehat{\mu_{b,D}}\left(\frac{\xi}{b}\right)
		=\cdots
		=\prod_{j=1}^{\infty}m_D(b^{-j}\xi).
	\end{aligned}
\end{equation}
By \eqref{eq:Fourier}
we obtain
\begin{equation}\label{eq:zero-product}
	\mathcal Z(\widehat{\mu_{b,D}})
	=\bigcup_{j\ge1}b^j\mathcal Z(m_D),
\end{equation}
where $m_D(\xi)=\frac{1}{\#D}\sum_{d\in D}e^{-2\pi i \xi d}$.
For a countable set $\Lambda\subset\mathbb R$,
define
\begin{equation}\label{eq:Q}
	Q_{\mu,\Lambda}(\xi)
	=\sum_{\lambda\in\Lambda}
	|\widehat{\mu}(\xi+\lambda)|^2,
	\qquad \xi\in\mathbb R.
\end{equation}
The following criterion of
Jorgensen and Pedersen \cite{JP}
characterizes orthogonality and completeness
in terms of this function.
\begin{theo}[Jorgensen--Pedersen criterion\cite{JP}]
	\label{thm:parseval}
	Let $\mu$ be a compactly supported
	Borel probability measure on $\mathbb R$,
	and let $\Lambda\subset\mathbb R$ be countable.
	Then the following statements hold:
	\begin{enumerate}[(1)]
		\item $E(\Lambda)$ is an orthonormal
		      family in $L^2(\mu)$ if and only if
		      $
			      Q_{\mu,\Lambda}(\xi)\le1
			      (\xi\in\mathbb R).
		      $

		\item $\Lambda$ is a spectrum of $\mu$
		      if and only if
		      $
			      Q_{\mu,\Lambda}(\xi)\equiv1
			      (\xi\in\mathbb R).
		      $

		\item If \textup{(1)} holds, then
		      $Q_{\mu,\Lambda}$ admits an
		      entire extension to $\mathbb C$.
	\end{enumerate}
\end{theo}
Hadamard triples play a central role in the construction and analysis of spectral
self-affine measures. The following characterization of Hadamard triples follows from
\cite[Lemma~2.1]{LabaWang} and \cite[Lemma~2.3]{Strichartz2000}. We state it in the notation used throughout this paper and omit the proof.
\begin{lem}
	\label{lem:hadamard-criterion}
	Let $b\ge2$ be an integer, and let
	$D,C\subset\mathbb Z$ be finite sets
	with $\#D=\#C=N\ge2$.
	Then the following statements are equivalent:
	\begin{enumerate}[(1)]
		\item $(b,D,C)$ is an integer
		      Hadamard triple.

		\item For any distinct
		      $c_1,c_2\in C$, $m_D\left(\frac{c_1-c_2}{b}\right)=0.
		      $

		\item For every $\xi\in\mathbb R$,
		      $\sum_{c\in C}\left|\widehat{\delta_{b^{-1}D}}(\xi+c)
			      \right|^2=1.$
	\end{enumerate}
\end{lem}

\subsection{Cyclotomic polynomials and rational mask zeros}
For an integer $n\ge1$, the $n$-th
cyclotomic polynomial is defined by
$$\Phi_n(x)=\prod_{\substack{1\le k\le n\\
			\gcd(k,n)=1}}
	\left(x-e^{\frac{2\pi i k}{n}}\right).$$
It is a monic polynomial in $\mathbb Z[x]$
and is irreducible over $\mathbb Q$,
with $\deg\Phi_n=\varphi(n),$ where $\varphi$ denotes Euler's totient function. Moreover, $x^n-1=\prod\limits_{d\mid n}\Phi_d(x).$ An important property is that $\Phi_n$
is the minimal polynomial over $\mathbb Q$
of every primitive $n$-th root of unity.
Consequently, for any $P(x)\in\mathbb Q[x]$
and any primitive $n$-th root of unity $\zeta$,
$$P(\zeta)=0 \quad\Longleftrightarrow\quad
	\Phi_n(x)\mid P(x).$$

For a nonempty finite digit set $D\subset\mathbb N_0$, define its mask polynomial by
$P_D(z)=\sum\limits_{d\in D}z^d.$ By the definition of the mask function, we have $m_D(\xi)=\frac{1}{\#D}P_D(e^{-2\pi i\xi}).$ Thus, if $t=\frac{u}{q}$ with $\gcd(q,u)=1$ and $q\ge2$, then $e^{-2\pi i \frac{u}{q}}$ is a primitive $q$-th root of unity. The preceding property gives
\begin{equation}\label{eq:rational-zero-equivalence}
	m_D\left(\frac{u}{q}\right)=0
	\quad\Longleftrightarrow\quad
	\Phi_q(x)\mid P_D(x).
\end{equation}
Define
\begin{equation*}\label{eq:R-definition}
	\mathcal R_D
	=\{q\ge2:\Phi_q(x)\mid P_D(x)\}.
\end{equation*}
Since $P_D$ is a nonzero polynomial and the cyclotomic polynomials are
distinct irreducible polynomials, $\mathcal R_D$ is finite.
Moreover, as $m_D(k)=1$ for every $k\in\mathbb Z$, the entire
set of rational zeros of $m_D$ is given by
\begin{equation}\label{eq:rational-mask-zero-set}
	\mathcal Z(m_D)\cap\mathbb Q
	=
	\bigcup_{q\in\mathcal R_D}
	\left\{
	\frac{u}{q}:
	u\in\mathbb Z,\ \gcd(u,q)=1
	\right\}.
\end{equation}
Thus $\mathcal R_D$ records precisely the possible denominators, in lowest terms,
of the rational zeros of $m_D$.

The following lemma gives a useful interpretation of this divisibility condition when the order is prime.

\begin{lem}\label{lem:prime-cyclotomic}
	Let $p$ be a prime and let $D\subset\mathbb {N}_0$ be a nonempty finite set. For
	$r=0,\ldots,p-1$, define $n_r=\#\{d\in D:d\equiv r\pmod{p\mathbb Z}\}.$
	Then $p\in \mathcal R_D$ if and only if $n_0=n_1=\cdots=n_{p-1}.$
\end{lem}
\begin{proof}
	Let $\zeta_p=e^{\frac{2\pi i}{p}}$. We have
	$P_D(\zeta_p)=\sum\limits_{r=0}^{p-1}n_r\zeta_p^r$.
	Set $F(z)=\sum\limits_{r=0}^{p-1}n_rz^r$.
	Since $\Phi_p$ is the minimal polynomial of $\zeta_p$
	over $\mathbb Q$, by the definition of $\mathcal R_D$,
	we have $p\in\mathcal R_D$ if and only if
	$\Phi_p(z)\mid F(z)$.
	As $\deg F\le p-1$ and
	$\Phi_p(z)=1+z+\cdots+z^{p-1}$,
	the latter condition holds if and only if
	$F(z)=c\Phi_p(z)$ for some constant $c$.
	Comparing coefficients yields
	$n_0=n_1=\cdots=n_{p-1}=c$.
\end{proof}

\section{The set of mask zeros.}
In this section, we focus on characterizing the zero sets of $m_D$ for  five-digit sets. We divide our analysis into two parts: the rational part and the irrational part.

\subsection{Rational mask zeros for five-digit sets.}
Recall that a vanishing sum of roots of unity is called \emph{minimal} if none of its
nonempty proper subsums vanishes. By Lam--Leung \cite[Theorem~4.8]{LamLeung},
every minimal vanishing sum that is not a rotated regular polygon of prime order
contains at least six terms. Consequently, every minimal vanishing sum
with at most five terms must be a rotated regular polygon of prime order $2$, $3$,
or $5$. We now consider the five-term vanishing
sum $\sum_{d\in D}\zeta_q^d=0$ with $\zeta_q=e^{-\frac{2\pi i}{q}}$, $q\in \mathcal R_D$. If it is minimal, it must be a rotated regular pentagon.
Otherwise, it contains a nonempty proper vanishing subsum, whose complement is also a nonempty vanishing sum.
Since every nonempty vanishing sum contains at least two terms,
the two parts must contain exactly two and three terms, respectively.
Therefore, every vanishing sum of five roots of unity has one of the following
two configurations.
\begin{enumerate}[(1)]
	\item The five summands form a rotated
	      regular pentagon.

	\item The five summands can be partitioned
	      into a two-term vanishing sum and
	      a three-term vanishing sum.
\end{enumerate}
Here the aforementioned partition is understood as a partition of the five elements of $D$. Although the digits in $D$ are distinct, their corresponding roots of
unity need not be distinct, and roots belonging to different parts may coincide.
These two configurations exhaust all possibilities.
We next translate
these two configurations
into congruence
conditions on the digits of $D$, thereby obtaining a complete
characterization of $\mathcal R_D$.

\begin{prop}\label{prop:rational-test}
	Let $D$ satisfy \eqref{eq:normalized-properties}.
	Then the following statements hold.
	\begin{enumerate}[(1)]
		\item $5\in\mathcal R_D$ if and only if $D$ is a
		      complete residue system modulo $5\mathbb Z$.

		\item  $q\in\mathcal R_D\setminus\{5\}$ if and only if
		      $6\mid q$ and there exists a partition
		      $D=\{u,v\}\sqcup\{r,s,t\}$ such that
		      \begin{equation}\label{eq:pair-congruence}
			      u-v\equiv\frac{q}{2}\pmod{q\mathbb Z}
			      \quad\text{and}\quad
			      \{r,s,t\}\equiv
			      \left\{
			      w,w+\frac{q}{3},
			      w+\frac{2q}{3}
			      \right\}
			      \pmod{q\mathbb Z}
		      \end{equation}
		      for some integer $w$.
	\end{enumerate}
\end{prop}

\begin{proof}
	(1) This follows directly from
	Lemma~\ref{lem:prime-cyclotomic} and the fact that
	$\#D=5$.

	(2) We first prove the necessity.
	Suppose that $q\in\mathcal R_D\setminus\{5\}$.
	By the definition of $\mathcal R_D$,
	$\Phi_q(z)\mid P_D(z)$.
	Let $\zeta_q=e^{\frac{2\pi i}{q}}$.
	By \eqref{eq:rational-zero-equivalence}, we have
	\begin{equation}\label{eq:five-roots}
		\sum_{d\in D}\zeta_q^d=0.
	\end{equation}
	By the preceding classification of five-term vanishing
	sums of roots of unity, there are two possible cases.

	\medskip
	\noindent\emph{Case 1: A rotated regular pentagon.}

	In this case, the five summands in \eqref{eq:five-roots}
	are of the form
	$\{\alpha\omega_5^j:0\le j\le4\}$, where
	$\omega_5=e^{\frac{2\pi i}{5}}$ and $|\alpha|=1$.
	Since $0\in D$, one of these summands is $1$.
	Hence $\alpha=\omega_5^{-j_0}$ for some
	$j_0\in\{0,1,2,3,4\}$, and thus
	$
		\{\zeta_q^d:d\in D\}
		=\{1,\omega_5,\omega_5^2,\omega_5^3,\omega_5^4\}.
	$
	In particular, $\zeta_q^{5d}=1$ for every $d\in D$,
	and hence $q\mid5d$.
	Since $\gcd(D)=1$, we obtain $q\mid5$.
	As $q\ge2$, it follows that $q=5$, a contradiction.

	\medskip
	\noindent\emph{Case 2: A two-term and a three-term
		vanishing sum.}

	In this case, there exists a partition
	$D=\{u,v\}\sqcup\{r,s,t\}$ such that
	$
		\zeta_q^u+\zeta_q^v=0$
	and
	$
		\zeta_q^r+\zeta_q^s+\zeta_q^t=0.
	$
	The first equality gives $\zeta_q^{u-v}=-1$.
	Hence $2\mid q$ and
	$
		u-v\equiv\frac{q}{2}\pmod{q\mathbb Z}.
	$
	Dividing the second equality by $\zeta_q^r$ gives
	$1+\zeta_q^{s-r}+\zeta_q^{t-r}=0$.
	It follows that $3\mid q$ and
	$
		\left\{\frac{s-r}{q},\frac{t-r}{q}\right\}
		\equiv
		\left\{\frac{1}{3},\frac{2}{3}\right\}
		\pmod{\mathbb Z}.
	$
	Consequently, $6\mid q$ and
	$
		\{r,s,t\}\equiv
		\left\{
		r,r+\frac{q}{3},r+\frac{2q}{3}
		\right\}
		\pmod{q\mathbb Z}.
	$
	This establishes the necessity.

	For the sufficiency, suppose that $6\mid q$ and
	\eqref{eq:pair-congruence} holds. We obtain
	$
		\zeta_q^u+\zeta_q^v
		=\zeta_q^v\left(\zeta_q^{u-v}+1\right)=0
	$
	and
	$
		\zeta_q^r+\zeta_q^s+\zeta_q^t
		=\zeta_q^w
		\left(
		1+\zeta_q^{\frac{q}{3}}
		+\zeta_q^{\frac{2q}{3}}
		\right)=0.
	$
	Hence $P_D(\zeta_q)=0$, and since $6\mid q$,
	we obtain $q\in\mathcal R_D\setminus\{5\}$.
	This completes the proof.
\end{proof}

\begin{rem}
	Under \eqref{eq:normalized-properties}, every
	$q\in\mathcal R_D$ satisfies
	$2\le q\le\frac{3}{2}\max D$.
	Indeed, if $q=5$, then $\max D\ge4$.
	Otherwise, by
	Proposition~\ref{prop:rational-test}\textup{(2)},
	the three digits in the triple are distinct and
	congruent modulo $\frac{q}{3}\mathbb Z$.
	Their largest and smallest elements therefore
	differ by at least $\frac{2q}{3}$.
	This gives a finite range in which to test the
	congruence conditions of
	Proposition~\ref{prop:rational-test}.
\end{rem}

For a prime $p$ and a nonzero integer $n$, let
$
	v_p(n)=\max\{k\in\mathbb N_0:p^k\mid n\}
$
(i.e., $v_p(n)=k$ if and only if
$p^k\mid n$ and $p^{k+1}\nmid n$),
and set $v_p(0)=+\infty$ by convention.We next show that both $v_2(q)$ and $v_3(q)$ are constant
on $\mathcal R_D\setminus\{5\}$.
This result will be crucial in proving the necessity
of Theorem~\ref{thm:main}.

\begin{prop}\label{prop:fixed-valuations}
	Let $D$ satisfy	\eqref{eq:normalized-properties}.
	Suppose that
	$\mathcal R_D\setminus\{5\}\ne\varnothing$.
	Then there exist positive integers $a,c$ such that
	\begin{equation*}
		v_2(q)=a,\qquad v_3(q)=c \qquad\text{ for all $q\in\mathcal R_D\setminus\{5\}$}.
	\end{equation*}
	Moreover, $2^a3^c\in\mathcal R_D.$
\end{prop}

\begin{proof}
	By Proposition~\ref{prop:rational-test},
	$q\in\mathcal R_D\setminus\{5\}$ implies that $6\mid q$.
	Hence $v_2(q),v_3(q)\ge1$.
	It suffices to show that both $v_2(q)$ and $v_3(q)$
	are constant on $\mathcal R_D\setminus\{5\}$,
	with respective values $a$ and $c$, and that
	$2^a3^c\in\mathcal R_D$.

	\medskip
	\noindent\emph{For $v_2(\cdot)$.}
	If there exist two integers $q$ and $q'$ in $\mathcal R_D\setminus\{5\}$ such that $v_2(q)\neq v_2(q')$.
	Without loss of generality, we may assume that
	$v_2(q)<v_2(q')$.
	Let $\{d_1,d_2\}\sqcup\{d_3,d_4,d_5\}$ be the
	partition of $D$ corresponding to $q$.
	Applying \eqref{eq:pair-congruence} to this partition,
	we obtain
	\begin{equation}\label{3.3}
		d_1\not\equiv d_2\pmod{2^{v_2(q)}\mathbb Z}
	\end{equation}
	and
	$
		d_3\equiv d_4\equiv d_5
		\pmod{2^{v_2(q)}\mathbb Z}.
	$
	Since $v_2(q)<v_2(q')$, the digits within each part
	of the partition corresponding to $q'$ are congruent
	modulo $2^{v_2(q)}\mathbb Z$.
	By \eqref{3.3}, $d_1$ and $d_2$ must belong to
	different parts of this partition.
	Thus, after relabeling if necessary, we may assume
	that the partition corresponding to $q'$ is
	$\{d_1,d_3\}\sqcup\{d_2,d_4,d_5\}$.
	Applying \eqref{eq:pair-congruence} again, we have
	$
		d_1\equiv d_3\pmod{2^{v_2(q')-1}\mathbb Z}
	$
	and
	$
		d_2\equiv d_4\equiv d_5
		\pmod{2^{v_2(q')}\mathbb Z}.
	$
	Combining these congruences with
	$d_3\equiv d_4\equiv d_5
		\pmod{2^{v_2(q)}\mathbb Z}$ and using
	$v_2(q)<v_2(q')$, we obtain
	$
		d_1\equiv d_2\equiv d_3\equiv d_4\equiv d_5
		\pmod{2^{v_2(q)}\mathbb Z},
	$
	which contradicts \eqref{3.3}.
	Hence $v_2(q)$ is constant on
	$\mathcal R_D\setminus\{5\}$.

	\medskip
	\noindent\emph{For $v_3(\cdot)$.}
	If there exist two integers $q$ and $q'$ in $\mathcal R_D\setminus\{5\}$ such that $v_3(q)\neq v_3(q')$.
	Without loss of generality, we may assume that
	$v_3(q)<v_3(q')$.
	Let $\{d_1,d_2\}\sqcup\{d_3,d_4,d_5\}$ be the
	partition of $D$ corresponding to $q$.
	By \eqref{eq:pair-congruence}, we have
	$$
		d_i\not\equiv d_j\pmod{3^{v_3(q)}\mathbb Z}
		\quad\text{for distinct }i,j\in\{3,4,5\}.
	$$
	On the other hand, since $v_3(q)<v_3(q')$,
	\eqref{eq:pair-congruence} implies that the digits
	within each part of the partition corresponding
	to $q'$ are congruent modulo $3^{v_3(q)}\mathbb Z$.
	Since at least two of $d_3,d_4,d_5$ belong to
	the same part of this partition, we may assume
	without loss of generality that
	$
		d_3\equiv d_4\pmod{3^{v_3(q)}\mathbb Z},
	$
	a contradiction.
	Hence $v_3(q)$ is constant on
	$\mathcal R_D\setminus\{5\}$.

	Finally, we prove that $2^a3^c\in\mathcal R_D$.
	Choose $q\in\mathcal R_D\setminus\{5\}$ with the
	corresponding partition
	$D=\{u,v\}\sqcup\{r,s,t\}$.
	By the above results, we may write
	$q=2^a3^ch$ with $\gcd(6,h)=1$.So we have
	\[
		\frac{q}{2}
		=\frac{2^a3^ch}{2}
		\in 2^a3^c\left(\frac{1}{2}+\mathbb Z\right)
		\quad\text{and}\quad
		\frac{q}{3}
		=\frac{2^a3^ch}{3}
		\in 2^a3^c\left(\pm\frac{1}{3}+\mathbb Z\right).
	\]
	By \eqref{eq:pair-congruence}, we obtain
	$
		u-v\equiv\frac{2^a3^c}{2}
		\pmod{2^a3^c\mathbb Z}
	$
	and
	$
		\{r,s,t\}\equiv
		\left\{
		w,w+\frac{2^a3^c}{3},
		w+\frac{2^{a+1}3^c}{3}
		\right\}
		\pmod{2^a3^c\mathbb Z}
	$
	for some integer $w$.
	Hence $2^a3^c\in\mathcal R_D$ by
	Proposition~\ref{prop:rational-test}.

	We finish the proof.
\end{proof}

\subsection{Real mask zeros for five-digit sets}
Proposition~\ref{prop:rational-test}
provides a complete characterization of the rational zeros of $m_D$ through the cyclotomic factors of $P_D$. However, the mask function may also have irrational
zeros, which are not covered by this characterization. We now determine the complete
real zero set of $m_D$ by using Chebyshev polynomials to reduce the problem to finding the common real zeros of two polynomials over $\mathbb Q$. Recall that the Chebyshev polynomials of the first and second kinds, denoted by $T_n$ and $U_n$,
respectively, are defined by
$$T_0(x)=1,\qquad T_1(x)=x,$$
$$T_{n+1}(x)=2xT_n(x)-T_{n-1}(x),\qquad n\ge1,$$
and
$$U_{-1}(x)=0,\qquad U_0(x)=1,$$
$$U_{n+1}(x)=2xU_n(x)-U_{n-1}(x),\qquad n\ge0.$$
They satisfy the identities
\begin{equation*}\label{eq:Chebyshev-identities}
	T_n(\cos\theta)=\cos(n\theta),
	\qquad
	\sin\theta\,U_{n-1}(\cos\theta)
	=\sin(n\theta),
	\quad n\ge0.
\end{equation*}
For these classical properties, see \cite{Rivlin}.
For any digit set $D$ satisfying \eqref{eq:normalized-properties},
define
\begin{equation}\label{eq:Chebyshev-polynomials}
	f_D(x)
	=\sum_{d\in D}T_d(x),     \quad
	g_D(x)
	=\sum_{d\in D}U_{d-1}(x), \quad
	h_D(x)
	=\gcd_{\mathbb Q[x]}
	(f_D(x),g_D(x)),
\end{equation}
where the greatest common divisor is chosen to be monic. Then, for any $\xi\in \mathbb{R}$ we have
\begin{eqnarray}\label{eq3.5}
	P_D(e^{-2\pi i\xi})
	&=&\sum\limits_{d\in D}e^{-2\pi i\xi d}\nonumber \\
	&=&\sum\limits_{d\in D}\bigl(\cos(2\pi\xi d)-i\sin(2\pi\xi d)\bigr)\nonumber\\
	&=&\sum\limits_{d\in D}T_d(\cos(2\pi\xi ))-i\sin(2\pi\xi)\sum\limits_{d\in D}U_{d-1}(\cos(2\pi\xi ))\nonumber\\
	&=&f_D(\cos(2\pi\xi ))-i\sin(2\pi\xi)\,g_D(\cos(2\pi\xi )).
\end{eqnarray}

Moreover, since the zeros of the greatest common divisor $h_D$
are precisely the common zeros of $f_D$ and $g_D$, we can determine
these zeros by solving a single polynomial equation.
The following proposition shows that all real zeros of $m_D$
can be recovered from the roots of $h_D$ in $(-1,1)$.
\begin{prop}\label{prop:complete-real-zeros}
	Let $D$ be the five-element digit set satisfying \eqref{eq:normalized-properties},
	and let $h_D$ be defined in \eqref{eq:Chebyshev-polynomials}. Set
	$\mathcal Z_D=\{x\in(-1,1):h_D(x)=0\}.$
	For each $x\in\mathcal Z_D$, define $\theta_x=\frac{1}{2\pi}\arccos x.$
	Then the complete real zero set of $m_D$ is
	\begin{equation}\label{eq:complete-mask-zeros}
		\mathcal Z(m_D)=\bigcup_{x\in\mathcal Z_D}\left((\theta_x+\mathbb Z)\cup(-\theta_x+\mathbb Z)\right).
	\end{equation}
\end{prop}
\begin{proof}
	For any $\xi\in\mathbb R$, according to \eqref{eq3.5}, we can implies that
	$$m_D(\xi)=0\Longleftrightarrow
		P_D(e^{-2\pi i \xi})=0
		\Longleftrightarrow
		f_D(\cos2\pi \xi)=\sin(2\pi\xi)g_D(\cos 2\pi\xi)=0.$$

	When $\xi\in\frac{1}{2}\mathbb Z$,
	since $\#D=5$, we have
	$
		P_D(e^{-2\pi i\xi})
		=\sum\limits_{d\in D}(\pm1)^d\ne0.
	$
	Thus $m_D$ has no zeros in $\frac{1}{2}\mathbb Z$.
	For $\xi\notin\frac{1}{2}\mathbb Z$,
	we have $\sin(2\pi\xi)\ne0$ and
	$\cos(2\pi\xi)\in(-1,1)$. Hence, by
	\eqref{eq:Chebyshev-polynomials}, we have
	$m_D(\xi)=0$ if and only if $h_D(\cos(2\pi\xi))=0$,
	or equivalently, $\cos(2\pi\xi)\in\mathcal Z_D$.
	By the definition of $\theta_x$, we obtain
	\eqref{eq:complete-mask-zeros}.
\end{proof}

\section{Properties of self-similar spectral measures.}

This section establishes a general counting estimate that
will be used to prove the necessity of Theorem~\ref{thm:main}. And the proof of Theorem \ref{lem:nonempty-rational-zero} will be given.
We first derive a rescaled Parseval identity for the
normalized digit set $D$.
Although $D$ satisfies \eqref{eq:normalized-properties},
the proof only requires that $D\subset\mathbb Z$ be a finite
set with $0\in D$ and $\#D\ge2$, without any assumption on
$\gcd(D)$. By translating the digit set, the result extends
to arbitrary finite integer digit sets with $\#D\ge2$.

\begin{lem}\label{lem:tight-frame}
	Let $b\ge2$ be an integer and $0\in D\subset\mathbb Z$
	with $\#D=N\ge2$.
	Suppose that $\mu_{b,D}$ is spectral with spectrum
	$\Lambda$. Then, for every integer $m\ge1$ and
	$f\in L^2(\mu)$,
	\begin{equation}\label{eq:tight-frame}
		\sum_{\lambda\in\Lambda}
		\left|
		\left\langle
		f,e_{\frac{\lambda}{b^m}}
		\right\rangle_{L^2(\mu_{b,D})}
		\right|^2
		=N^m\|f\|_{L^2(\mu_{b,D})}^2.
	\end{equation}
\end{lem}
\begin{proof}
	Let $T=T(b,D)$ and $\tau_d(x)=\frac{x+d}{b}$ for any $d\in D$.
	By \cite[Theorem~3.4]{DutkayHanJorgensen}, the spectrality
	of $\mu_{b,D}$ implies that $(b,D)$ satisfies the no-overlap
	condition, i.e.,
	$$\mu_{b,D}(\tau_d(T)\cap\tau_{d'}(T))=0
		\qquad\text{for all distinct }d,d'\in D.$$
	For any Borel set $A\subset T$ and $d\ne d'$, since
	$\mu_{b,D}$ is supported on $T$, by the self-similar identity
	\eqref{eq:self-similar-identity}, we have
	$
		\mu_{b,D}(\tau_{d'}^{-1}\circ\tau_d(A))
		\leq\mu_{b,D}\left(\tau_{d'}^{-1}\bigl(
			\tau_d(T)\cap\tau_{d'}(T)\bigr)\right)
		\leq N\mu_{b,D}(\tau_d(T)\cap\tau_{d'}(T))=0.
	$
	Hence
	$$\mu_{b,D}(\tau_d(A))
		=\frac{1}{N}\sum_{d'\in D}
		\mu_{b,D}\circ\tau_{d'}^{-1}(\tau_d(A))
		=\frac{1}{N}\mu_{b,D}(A).$$
	For a word $w=(d_1,\ldots,d_m)\in D^m$, define
	$\tau_w=\tau_{d_m}\circ\cdots\circ\tau_{d_1}$ and
	$d_w=\sum\limits_{j=1}^{m}b^{j-1}d_j$.
	Then $\tau_w(x)=\frac{x+d_w}{b^m}$.
	Iterating the preceding measure scaling property, we obtain
	\begin{equation}\label{eq4.02}
		\mu_{b,D}(\tau_w(A))=\frac{1}{N^m}\mu_{b,D}(A),
		\qquad\text{for any Borel set }A\subset T.
	\end{equation}
	Fix $w\in D^m$. For any $f\in L^2(\mu_{b,D})$, define
	$$F(y)=\begin{cases}
			f(b^my-d_w), & y\in\tau_w(T),    \\
			0,           & y\notin\tau_w(T).
		\end{cases}$$
	By \eqref{eq4.02}, we have
	$$
		\begin{aligned}
			\|F\|_{L^2(\mu_{b,D})}^2
			 & =\int_{\tau_w(T)}|F(y)|^2\,d\mu_{b,D}(y)
			=\frac{1}{N^m}
			\int_T|F(\tau_w(x))|^2\,d\mu_{b,D}(x)          \\
			 & =\frac{1}{N^m}\int_T|f(x)|^2\,d\mu_{b,D}(x)
			=\frac{1}{N^m}\|f\|_{L^2(\mu_{b,D})}^2.
		\end{aligned}
	$$
	Similarly, for every $\lambda\in\Lambda$,
	$$
		\begin{aligned}
			\langle F,e_\lambda\rangle_{L^2(\mu_{b,D})}
			 & =\int_{\tau_w(T)}
			F(y)e^{-2\pi i\lambda y}\,d\mu_{b,D}(y)
			=\frac{1}{N^m}\int_T f(x)
			e^{-2\pi i\frac{\lambda(x+d_w)}{b^m}}
			\,d\mu_{b,D}(x)      \\
			 & =\frac{1}{N^m}
			e^{-2\pi i\frac{d_w\lambda}{b^m}}
			\left\langle
			f,e_{\frac{\lambda}{b^m}}
			\right\rangle_{L^2(\mu_{b,D})}.
		\end{aligned}
	$$
	Since $\Lambda$ is a spectrum of $\mu_{b,D}$,
	Parseval's identity yields
	$$
		\frac{1}{N^m}\|f\|_{L^2(\mu_{b,D})}^2
		=\|F\|_{L^2(\mu_{b,D})}^2
		=\sum_{\lambda\in\Lambda}
		|\langle F,e_\lambda\rangle_{L^2(\mu_{b,D})}|^2
		=\frac{1}{N^{2m}}
		\sum_{\lambda\in\Lambda}
		\left|
		\left\langle
		f,e_{\frac{\lambda}{b^m}}
		\right\rangle_{L^2(\mu_{b,D})}
		\right|^2.
	$$
	Multiplying both sides by $N^{2m}$ proves
	\eqref{eq:tight-frame}.
\end{proof}

We recall the following finite version of Ramsey's theorem \cite{Ramsey}, stated in a form suitable for our purposes.
\begin{theo}\label{thm:finite-ramsey}
	Let $k,m,n$ be positive integers with $n\ge k$, and let $\mathcal A^{(k)}$ denote the set of all $k$-element subsets of a finite set $\mathcal A$. Then there exists a positive integer $N=N(k,m,n)$ such that whenever $\#\mathcal A\ge N$, for any partition $\mathcal A^{(k)}=\mathcal A_1\sqcup\cdots\sqcup\mathcal A_m,$
	there exist a subset $\mathcal T\subset\mathcal A$ with $\#\mathcal T=n$ and an index
	$i\in\{1,\ldots,m\}$ such that $\mathcal T^{(k)}\subseteq\mathcal A_i$.
\end{theo}

\begin{lem}\label{lem:rational-classes}
	Let $b\ge2$ be an integer, and let $D\subset\mathbb Z$
	be a finite digit set with $\#D\ge2$.
	Then every nonempty $\mu_{b,D}$-orthogonal set $\Lambda$
	satisfies the following properties.
	\begin{enumerate}[(1)]
		\item Define a relation $\sim$ on $\Lambda$ by
		      $$\lambda\sim\lambda'
			      \quad\Longleftrightarrow\quad
			      \lambda-\lambda'\in\mathbb Q,
			      \qquad \lambda,\lambda'\in\Lambda.$$
		      Clearly, $\sim$ is an equivalence relation on $\Lambda$.
		      For each $\alpha\in\Lambda$, the corresponding
		      equivalence class is
		      $[\alpha]=\{\lambda\in\Lambda:
			      \lambda-\alpha\in\mathbb Q\}.$
		      Then $\Lambda$ has only finitely many distinct
		      equivalence classes.

		\item Let $M$ be a positive common multiple of the
		      reduced denominators of all rational elements of
		      $\mathcal Z(m_D)\cap [0,1)$, with $M=1$ if there
		      are none.
		      By \textup{(1)}, we may choose representatives
		      $\alpha_1,\ldots,\alpha_\kappa\in\Lambda$
		      of all distinct equivalence classes.
		      For each $1\le i\le\kappa$, define
		      $\Lambda_i=\{\lambda\in\Lambda:
			      \lambda-\alpha_i\in\mathbb Q\}.$
		      Then
		      \begin{equation}\label{eq:frequency-lattices}
			      \Lambda
			      =\Lambda_1\sqcup\cdots\sqcup\Lambda_\kappa,
			      \qquad
			      \Lambda_i\subset
			      \alpha_i+\frac{b}{M}\mathbb Z
			      \quad(1\le i\le\kappa),
		      \end{equation}
		      where $\sqcup$ denotes disjoint union.
	\end{enumerate}
\end{lem}
\begin{proof}
	By the Fourier zero-set formula
	\eqref{eq:zero-product} and the
	$1$-periodicity of $m_D$, we have
	\begin{equation}\label{eq:zero-representation}
		\mathcal Z(\widehat{\mu_{b,D}})
		=\bigcup_{j\ge1}
		b^j\bigl((\mathcal Z(m_D)\cap[0,1))+\mathbb Z\bigr).
	\end{equation}

	$(1).$ Suppose, to the contrary, that $\Lambda$ has infinitely many distinct equivalence
	classes. Choosing one representative from each class, and let $S$ be the resulting infinite set. By orthogonality, \eqref{eq:zero-representation} and the definition of the equivalence relation, for any $\lambda,\lambda'\in S$ with $\lambda<\lambda'$, there exist $j\ge1$, and $\theta\in\mathcal Z(m_D)\cap[0,1)\cap \mathbb{Q}^c$ such that
	$$\lambda'-\lambda\in b^{j}(\theta+\mathbb{Z}).$$
	As $\mathcal Z(m_D)\cap[0,1)$ is finite, write
	$$\mathcal Z(m_D)\cap[0,1)\cap\mathbb Q^c=\{\theta_1,\ldots,\theta_r\},\qquad r\ge1.$$
	Choose a finite subset $\mathcal A\subset S$ with $\#\mathcal A\ge N(2,r,4),$ where $N(2,r,4)$ is given by 	Theorem~\ref{thm:finite-ramsey}. We partition $\mathcal A^{(2)}$ according to the irrational mask zeros $\theta_1,\ldots,\theta_r$. For each pair $\{\lambda,\lambda'\}\in\mathcal A^{(2)}$ with $\lambda<\lambda'$, choose exactly one index $\ell\in\{1,\ldots,r\}$ for which $\lambda'-\lambda\in b^{j}(\theta_\ell+\mathbb{Z})$ holds for some $j\ge1$.
	For each $\ell=1,\ldots,r$, let $\mathcal A_\ell$ be the set of all pairs
	for which $\ell$ is the chosen index. Then
	$\mathcal A^{(2)}=\mathcal A_1\sqcup\cdots\sqcup\mathcal A_r.$
	By Theorem~\ref{thm:finite-ramsey} with $k=2$, $m=r$, and $n=4$, there exist a subset
	$\mathcal T\subset\mathcal A$ with $\#\mathcal T=4$ and an index 	$\ell_0\in\{1,\ldots,r\}$ such that $\mathcal T^{(2)}\subset\mathcal A_{\ell_0}.$
	Write
	$$\mathcal T=\{\lambda_1,\lambda_2,\lambda_3,\lambda_4\},\qquad
		\lambda_1<\lambda_2 <\lambda_3<\lambda_4.$$
	By the definition of $\mathcal A_{\ell_0}$, for every
	$1\le i<j\le4$, there exist integers $a_{ij}\ge1$
	and $n_{ij}$ such that
	\begin{equation}\label{eq:ramsey-common-zero}
		\lambda_j-\lambda_i
		=b^{a_{ij}}(\theta_{\ell_0}+n_{ij}).
	\end{equation}
	For any $1\le i<j<k\le4$, using $(\lambda_j-\lambda_i)+(\lambda_k-\lambda_j)
		=\lambda_k-\lambda_i$ and \eqref{eq:ramsey-common-zero}, we obtain
	$$\begin{aligned}
			(b^{a_{ij}}+b^{a_{jk}}
			-b^{a_{ik}})\theta_{\ell_0}
			=
			b^{a_{ik}}n_{ik}
			-b^{a_{ij}}n_{ij}
			-b^{a_{jk}}n_{jk}
			\in\mathbb Z.
		\end{aligned}$$
	Since $\theta_{\ell_0}$ is irrational and its coefficient is an integer, we must have
	\begin{equation}\label{eq:power-identity}
		b^{a_{ij}}+b^{a_{jk}}
		=b^{a_{ik}}.
	\end{equation}
	We claim that \eqref{eq:power-identity} forces
	$$b=2,\qquad a_{ij}=a_{jk},\qquad a_{ik}=a_{ij}+1.$$
	Indeed, if $a_{ij}<a_{jk}$, then
	$a_{ik}>a_{jk}>a_{ij}$, and hence
	$1+b^{a_{jk}-a_{ij}}=b^{a_{ik}-a_{ij}},$
	which is impossible modulo $b$.
	The case $a_{jk}<a_{ij}$ is excluded similarly. Hence $a_{ij}=a_{jk}$, and \eqref{eq:power-identity} reduces to $2=b^{a_{ik}-a_{ij}}$ which can implies $b=2$, $ a_{ik}-a_{ij}=1$. Applying the claim to the triples 	$(\lambda_1,\lambda_2,\lambda_3)$ and $(\lambda_2,\lambda_3,\lambda_4)$ gives
	$a_{12}=a_{23}=a_{34},a_{13}=a_{12}+1.$ But, applying it to $(\lambda_1,\lambda_3,\lambda_4)$ also yields $a_{13}=a_{34},$ a contradiction.
	Therefore such a subset $\mathcal T$ cannot exist, contradicting 	Theorem~\ref{thm:finite-ramsey}. Hence $\Lambda$ has only finitely many equivalence classes. This proves \textup{(1)}.

	\textup{(2).}
	Clearly, $\Lambda=\Lambda_1\sqcup\cdots\sqcup\Lambda_\kappa$.
	Fix $1\le i\le\kappa$ and $\lambda\in\Lambda_i$.
	If $\lambda\ne\alpha_i$, orthogonality and
	\eqref{eq:zero-representation} give
	$\lambda-\alpha_i=b^j(\theta+n)$
	for some integer $j\ge1$, $n\in\mathbb Z$, and
	$\theta\in\mathcal Z(m_D)\cap[0,1)$.
	Since $\lambda-\alpha_i\in\mathbb Q$ and $b$ is an
	integer, we have $\theta\in\mathbb Q$.
	By the definition of $M$, $M\theta\in\mathbb Z$,
	and hence
	$\frac{M}{b}(\lambda-\alpha_i)
		=b^{j-1}(M\theta+Mn)\in\mathbb Z.$
	The same conclusion holds trivially when
	$\lambda=\alpha_i$.
	Since $\lambda\in\Lambda_i$ was arbitrary, we obtain
	$\Lambda_i\subset\alpha_i+\frac{b}{M}\mathbb Z,
		1\le i\le\kappa,$
	completing the proof of \textup{(2)}.
\end{proof}
We now prove Theorem~\ref{lem:nonempty-rational-zero}.
\begin{proof}[Proof of Theorem~\ref{lem:nonempty-rational-zero}]
	Suppose that the mask function $m_D$ has no rational zeros.
	Since $b$ is an integer, the Fourier zero-set formula
	\eqref{eq:zero-representation} gives
	$\mathcal Z(\widehat{\mu_{b,D}})\cap\mathbb Q=\varnothing$.
	Let $\Lambda$ be any nonempty $\mu_{b,D}$-orthogonal
	frequency set.
	By Lemma~\ref{lem:rational-classes} with $M=1$,
	there exist a positive integer $\kappa$ and real numbers
	$\alpha_1,\ldots,\alpha_\kappa$ such that
	$\Lambda=\bigsqcup\limits_{r=1}^{\kappa}\Lambda_r,
		\Lambda_r\subset\alpha_r+b\mathbb Z.$
	If there exist two distinct frequencies
	$\lambda,\lambda'\in\Lambda_r$, then
	$\lambda-\lambda'\in\mathbb Q$.
	However, the orthogonality of $\Lambda$ implies that
	$\widehat{\mu_{b,D}}(\lambda-\lambda')=0$,
	contradicting
	$\mathcal Z(\widehat{\mu_{b,D}})\cap\mathbb Q=\varnothing$.
	Thus each $\Lambda_r$ contains at most one frequency,
	and hence $\#\Lambda\le\kappa<\infty$.
	Finally, since $\#D\ge2$, the support of $\mu_{b,D}$
	is infinite, so $L^2(\mu_{b,D})$ is infinite dimensional.
	Therefore, $\mu_{b,D}$ cannot admit a finite exponential
	orthonormal basis.
	Consequently, spectrality implies that
	$\mathcal Z(m_D)\cap\mathbb Q\ne\varnothing$.
\end{proof}

The following result relates the number of digits to the prime divisors
of the dilation factor and will be used in the proof of Theorem~\ref{thm:main}.

\begin{prop}\label{prop:cover-bound}
	Let $b\ge2$ be an integer, and let $D\subset \mathbb{Z}$ be a finite digit set with $\#D=N\geq2$. Suppose that $\mu_{b,D}$ is spectral and that there exist distinct primes
	$p_1,\ldots,p_s$ and positive integers $a_1,\ldots,a_s$ such that
	\begin{equation}\label{eq:cover-condition}
		\forall q\in\mathcal R_D,\quad
		\exists i\in\{1,\ldots,s\}
		\text{ such that }
		v_{p_i}(q)=a_i.
	\end{equation}
	Then
	\begin{equation*}\label{eq:cover-conclusion}
		N\le
		\prod_{\substack{1\le i\le s\\p_i\mid b}}p_i,
	\end{equation*}
	where an empty product is understood
	to be $1$.
\end{prop}
\begin{proof}
	Let $\Lambda$ be a spectrum of $\mu_{b,D}$.
	For each $m\ge1$, we partition $\Lambda$ into a controlled number of subsets such that the family $\left\{e_{\frac{\lambda}{b^m}}:\lambda\in\Gamma\right\}$ is orthonormal in $L^2(\mu_{b,D})$ for every subset $\Gamma$ in the partition. We then compare Bessel's inequality with the tight-frame identity in Lemma~\ref{lem:tight-frame}.

	First, we partitioning the spectrum $\Lambda$.
	By Lemma~\ref{lem:rational-classes}, there exist positive integers
	$\kappa,M$ and real numbers $\alpha_1,\ldots,\alpha_\kappa$
	such that
	$$\Lambda=\bigsqcup_{r=1}^{\kappa}\Lambda_r,
		\qquad\Lambda_r\subset\alpha_r+\frac{b}{M}\mathbb Z.$$
	Here $\kappa$ and $M$ are independent of $m$. By replacing $M$ with a suitable
	multiple, we may assume that
	$$p_i^{a_i}\mid M,\qquad 1\le i\le s,$$
	without changing these inclusions. Fix $m\ge1$. For each $\lambda\in\Lambda_r$,
	there exists a unique integer $k$ such that
	\begin{equation}\label{eq:grid-at-m}
		\frac{\lambda}{b^m}
		=\frac{\alpha_r}{b^m}
		+\frac{k}{Mb^{m-1}}.
	\end{equation}
	We now partition each $\Lambda_r$ according to certain coefficients
	in the base-$p_i$ expansions of the corresponding integers $k$.
	For each $i\in\{1,\ldots,s\}$, write $k$ in base $p_i$ modulo
	$p_i^{v_{p_i}(Mb^{m-1})}$ as
	$k\equiv\sum\limits_{\ell=0}^{v_{p_i}(Mb^{m-1})-1}
		c_\ell p_i^\ell
		\pmod{p_i^{v_{p_i}(Mb^{m-1})}},$
	where $c_\ell\in\{0,1,\ldots,p_i-1\}$.
	These coefficients are uniquely determined by the residue class of $k$ modulo
	$p_i^{v_{p_i}(Mb^{m-1})}$. We select the coefficients at the positions
	\begin{equation}\label{eq:selected-positions}
		v_{p_i}(Mb^{m-1})
		-a_i-jv_{p_i}(b),
		\qquad j=0,\ldots,m-1.
	\end{equation}
	These positions are nonnegative, because
	$$v_{p_i}(Mb^{m-1})-a_i-jv_{p_i}(b)=v_{p_i}(M)-a_i
		+(m-1-j)v_{p_i}(b)\ge0,$$
	where we used $p_i^{a_i}\mid M$. Moreover, since $a_i\ge1$,
	every selected position is less than $v_{p_i}(Mb^{m-1})$.

	If $p_i\mid b$, then $v_{p_i}(b)\ge1$, so the $m$ selected positions are
	distinct. Since each coefficient has $p_i$ possible values, there
	are at most $p_i^m$ possible choices of these coefficients.

	If $p_i\nmid b$, then $v_{p_i}(b)=0$, so all selected positions coincide.
	In this case, there are at most $p_i$ possible choices.
	We group each $\Lambda_r$ by requiring that their corresponding integers
	$k$ have the same coefficients at every selected position for all
	$p_1,\ldots,p_s$. Consequently, $\Lambda$ is partitioned into at most
	\begin{equation}\label{eq:number-groups}
		\kappa
		\prod_{\substack{1\le i\le s\\p_i\nmid b}}p_i
		\prod_{\substack{1\le i\le s\\p_i\mid b}}p_i^m
	\end{equation}
	subsets.

	Secondly, we prove the orthogonality within each subset.
	We claim that, for every subset $\Gamma\subset\Lambda_r$ obtained
	by the grouping in above, the family
	$\left\{e_{\frac{\lambda}{b^m}}:\lambda\in\Gamma\right\}$
	is orthonormal in $L^2(\mu_{b,D})$.
	Fix such a subset $\Gamma$, and take two distinct frequencies
	$\lambda,\lambda'\in\Gamma$. Let $k,k'$ be their corresponding
	integers in \eqref{eq:grid-at-m}, then
	$\frac{\lambda-\lambda'}{b^m}=\frac{k-k'}{Mb^{m-1}}.$
	We claim that
	\begin{equation}\label{eq:nonvanishing-finite-mask}
		\prod_{j=0}^{m-1}m_D\left(\frac{\lambda-\lambda'}{b^{m-j}}\right)\ne0.
	\end{equation}
	Suppose, to the contrary, that
	$m_D\left(\frac{\lambda-\lambda'}{b^{m-j_0}}\right)=0$ for some
	$j_0\in\{0,\ldots,m-1\}$. Since $\frac{\lambda-\lambda'}{b^{m-j_0}}
		=\frac{b^{j_0}(k-k')}{Mb^{m-1}}\in\mathbb Q,$
	let $q\ge2$ be its denominator in lowest terms.
	By \eqref{eq:rational-mask-zero-set}, we have $q\in\mathcal R_D$.
	The condition \eqref{eq:cover-condition} therefore gives an index
	$i_0\in\{1,\ldots,s\}$ such that $v_{p_{i_0}}(q)=a_{i_0}>0.$ Since $q$ is the reduced denominator of $\frac{\lambda-\lambda'}{b^{m-j_0}}$, we have
	$v_{p_{i_0}}(q)=\max\bigl\{v_{p_{i_0}}(Mb^{m-1})-v_{p_{i_0}}(k-k')
		{}-j_0v_{p_{i_0}}(b),\,0\bigr\}.$
	Because $v_{p_{i_0}}(q)=a_{i_0}>0$,
	it follows that
	\begin{equation}\label{eq:valuation-conflict}
		v_{p_{i_0}}(k-k')
		=v_{p_{i_0}}(Mb^{m-1})
		-a_{i_0}-j_0v_{p_{i_0}}(b).
	\end{equation}
	The right-hand side is exactly one of the selected positions
	in \eqref{eq:selected-positions}. Denote this position by $h$.
	Then
	$v_{p_{i_0}}(k-k')=h$ implies
	$$k\equiv k'\pmod{p_{i_0}^h},
		\qquad
		k\not\equiv k'\pmod{p_{i_0}^{h+1}}.$$
	By the uniqueness of the base-$p_{i_0}$ expansion with
	coefficients in $\{0,1,\ldots,p_{i_0}-1\}$, the coefficients of $k$ and
	$k'$ agree at all positions below $h$, but differ at position $h$.
	However, $h$ is one of the positions selected in \eqref{eq:selected-positions}.
	Since $\lambda,\lambda'$ belong to the same subset $\Gamma$, the corresponding integers $k,k'$ must have the same coefficient at this position. This is a contradiction.
	Therefore,
	$$m_D\left(\frac{\lambda-\lambda'}{b^{m-j}}\right)\ne0,
		\qquad j=0,\ldots,m-1,$$
	which proves
	\eqref{eq:nonvanishing-finite-mask}.
	Since $\Lambda$ is a spectrum
	of $\mu_{b,D}$, the distinct $\lambda,\lambda'$ are orthogonal.
	We obtain
	$$
		0
		=\widehat{\mu_{b,D}}(\lambda-\lambda')
		=\left(
		\prod_{j=0}^{m-1}m_D\left(\frac{\lambda-\lambda'}{b^{m-j}}\right)
		\right)\widehat{\mu_{b,D}}\left(\frac{\lambda-\lambda'}{b^{m}}\right).
	$$
	By \eqref{eq:nonvanishing-finite-mask},
	$\widehat{\mu_{b,D}}\left(
		\frac{\lambda-\lambda'}{b^m}\right)=0.$
	So the family $\left\{e_{\frac{\lambda}{b^m}}:\lambda\in\Gamma\right\}$
	is orthonormal in $L^2(\mu_{b,D})$.

	Finally, we establish the desired inequality.
	Applying Bessel's inequality to each subset and summing, we obtain, for every
	$f\in L^2(\mu_{b,D})$,
	$$\sum_{\lambda\in\Lambda}
		\left|
		\left\langle
		f,e_{\frac{\lambda}{b^m}}
		\right\rangle
		\right|^2
		\le
		\kappa
		\prod_{\substack{1\le i\le s \\p_i\nmid b}}p_i
		\prod_{\substack{1\le i\le s \\p_i\mid b}}p_i^m
		\|f\|^2.$$
	On the other hand, the identity \eqref{eq:tight-frame}
	in Lemma~\ref{lem:tight-frame} gives
	$\sum\limits_{\lambda\in\Lambda}\left|\left\langle f,e_{\frac{\lambda}{b^m}}
		\right\rangle\right|^2=N^m\|f\|^2.	$
	Comparing these expressions	and taking $f\ne0$, we obtain
	$N^m\le\kappa\prod\limits_{\substack{1\le i\le s\\p_i\nmid b}}p_i
		\left(\prod\limits_{\substack{1\le i\le s\\p_i\mid b}}p_i
		\right)^m.$
	Taking $m$-th roots yields
	$N\le\left(	\kappa\prod\limits_{\substack{1\le i\le s\\p_i\nmid b}}p_i
		\right)^{\frac{1}{m}}\prod\limits_{\substack{1\le i\le s\\p_i\mid b}}p_i.$
	Since $\kappa$ and $p_1,\ldots,p_s$ are independent of $m$, the factor raised to
	the power $\frac{1}{m}$ converges to $1$ as $m\to\infty$. Therefore,
	$N\le\prod\limits_{\substack{1\le i\le s\\p_i\mid b}}p_i.$
\end{proof}

\section{The proof of Theorem~\ref{thm:main} and applications.}
We now prove Theorem~\ref{thm:main} and derive consequences for
rational Hadamard triples and translational tilings. We then illustrate the classification with examples exhibiting different structures of the mask zeros.

\subsection{The proof and consequences.}

\begin{proof}[Proof of Theorem~\ref{thm:main}]
	\textbf{Necessity.}
	Suppose that $\mu_{b,D}$ is spectral.
	We first prove that $5\in\mathcal R_D$.
	By Theorem~\ref{lem:nonempty-rational-zero}, we know that
	$\mathcal R_D\ne\varnothing$.
	Assume, to the contrary, that $5\notin\mathcal R_D$.
	By Proposition~\ref{prop:rational-test},
	every $q\in\mathcal R_D$ satisfies condition \textup{(2)}.
	By Proposition~\ref{prop:fixed-valuations},
	there exists a positive integer $a$ such that
	$v_2(q)=a$ for all $q\in\mathcal R_D$.
	Thus the condition \eqref{eq:cover-condition} holds with
	$s=1$, $p_1=2$, and $a_1=a$.
	Applying Proposition~\ref{prop:cover-bound}, we obtain
	$5=\#D\leq
		\prod\limits_{\substack{1\leq i\leq1\\p_i\mid b}}p_i
		\leq2$,
	a contradiction.
	Therefore, $5\in\mathcal R_D$.
	By Proposition~\ref{prop:rational-test}\textup{(1)},
	$D$ is a complete residue system modulo $5\mathbb Z$.
	Thus
	\begin{equation}\label{eq:E-complete}
		D\equiv\{0,1,2,3,4\}
		\pmod{5\mathbb Z}.
	\end{equation}
	It remains to prove that $5\mid b$.
	By Proposition~\ref{prop:rational-test},
	every element of $\mathcal R_D$ is either $5$ or
	satisfies condition \textup{(2)}.
	If $\mathcal R_D=\{5\}$, take
	$s=1$, $p_1=5$, and $a_1=1$.
	Then the condition \eqref{eq:cover-condition} holds.
	Otherwise, by Proposition~\ref{prop:fixed-valuations},
	there exists a positive integer $a$ such that
	$v_2(q)=a$ for all
	$q\in\mathcal R_D\setminus\{5\}$.
	In this case, take $s=2$, $p_1=2$, $p_2=5$,
	and $a_1=a$, $a_2=1$.
	The condition \eqref{eq:cover-condition} also holds,
	since $v_5(5)=1$ and $v_2(q)=a$ for all
	$q\in\mathcal R_D\setminus\{5\}$.
	Suppose that $5\nmid b$.
	In either case, Proposition~\ref{prop:cover-bound} yields
	$5=\#D\leq
		\prod\limits_{\substack{1\le i\le s\\p_i\mid b}}p_i
		\leq2$,
	a contradiction.
	Therefore, $5\mid b$, which completes the necessity.

	\medskip
	\textbf{Sufficiency.}
	Conversely, suppose that $5\mid b$ and \eqref{eq:E-complete} holds.
	Set $L=\frac{b}{5}\{-2,-1,0,1,2\} \subset\mathbb Z.$
	For any distinct $c_1,c_2\in L$, write
	$c_1=\frac{br_1}{5}, c_2=\frac{br_2}{5},$
	where $r_1,r_2\in\{-2,-1,0,1,2\}$. Since $r_1\not\equiv r_2\pmod{5\mathbb Z}$
	and $D$ is a complete residue system modulo $5\mathbb Z$, we have
	$m_D\left(\frac{c_1-c_2}{b}\right)
		=m_D\left(\frac{r_1-r_2}{5}\right)=0.$
	Thus, by Lemma~\ref{lem:hadamard-criterion}, $(b,D,L)$ is an integer Hadamard
	triple. We now apply the theorem of \L aba--Wang
	\cite[Theorem~1.2]{LabaWang}.
	Indeed, $0\in L$ and, since $0\in D$, we have
	$\gcd(D-D)=\gcd(D)=1$.
	Moreover, since $5\mid b$ and $b\ge2$, we have $b\ge5$,
	and hence
	$
		L\subseteq\left[-\frac{2b}{5},\frac{2b}{5}\right]
		\subseteq[2-b,b-2].
	$
	It follows that $\Lambda(b,L)$, defined in \eqref{eq:finite-expansions},
	is a spectrum of $\mu_{b,D}$. Consequently, $\mu_{b,D}$ is spectral.
	\qedhere
\end{proof}

\begin{coro}\label{cor:rational-compatibility}
	Let $b\ge2$ be an integer, and let $E\subset\mathbb Z$
	be a digit set with $\#E=5$.
	Write $E=d_0+gD$ with $0\in D\subset\mathbb N_0$
	and $\gcd(D)=1$, where $d_0\in\mathbb Z$ and $g\ge1$
	is an integer.
	Then the following statements are equivalent.
	\begin{enumerate}[(1)]
		\item There exists a finite set $C\subset\mathbb Q$
		      with $0\in C$ such that $(b,E,C)$ is a rational
		      Hadamard triple.

		\item $D$ is a complete residue system
		      modulo $5\mathbb Z$.
	\end{enumerate}
	Consequently, $\mu_{b,E}$ is spectral if and only if
	$5\mid b$ and there exists a finite set $C\subset\mathbb Q$
	with $0\in C$ such that $(b,E,C)$ is a rational
	Hadamard triple.
\end{coro}
\begin{proof}
	Suppose first that $(b,E,C)$ is a rational Hadamard triple.
	Since $C\subset\mathbb Q$ is finite, choose a positive
	integer $k$ such that $kC\subset\mathbb Z$.
	The identity
	$\frac{d(kc)}{kb}=\frac{dc}{b}$, where $d\in E$ and
	$c\in C$, shows that $(kb,E,kC)$ is an integer
	Hadamard triple.
	By the Hadamard-triple spectrality theorem \cite{DHL},
	$\mu_{kb,E}$ is spectral.
	Since $E=d_0+gD$, the affine invariance of spectrality
	implies that $\mu_{kb,D}$ is spectral.
	By Theorem~\ref{thm:main}, $D$ is a complete residue
	system modulo $5\mathbb Z$.
	Conversely, suppose that $D$ is a complete residue
	system modulo $5\mathbb Z$.
	Let $C=\frac{b}{5g}\{0,1,2,3,4\}$.
	It is easy to see that $(b,E,C)$ is a rational
	Hadamard triple.
	Finally, since $\mu_{b,E}$ is spectral if and only if
	$\mu_{b,D}$ is spectral, the last assertion follows
	directly from the equivalence above and
	Theorem~\ref{thm:main}.
\end{proof}
Coven and Meyerowitz \cite{CovenMeyerowitz1999}
established cyclotomic criteria for translational
tilings of $\mathbb Z$ by finite sets, while
Lagarias and Wang \cite{LagariasWang1996} studied
the periodic structure of translational tilings
of $\mathbb R$ by bounded sets.
In particular, a finite set $D\subset\mathbb Z$
is a complete residue system modulo $5\mathbb Z$
if and only if $\mathbb Z=D\oplus5\mathbb Z$,
or equivalently,
\begin{equation}\label{eq:five-digit-tiling}
	\mathbb R
	=(D+[0,1))\oplus5\mathbb Z,
\end{equation}
where $\oplus$ denotes a disjoint translational tiling.
This observation yields the following consequence
of our main theorem.
This observation yields the following consequence of our main theorem.
\begin{coro}\label{cor:spectrality-and-tiling}
	Let $b\ge2$ be an integer, and let $E\subset\mathbb Z$ consist of five
	distinct elements. Set $d_0=\min E, g=\gcd\{d-d_0:d\in E\},$
	and
	$D=\left\{\frac{d-d_0}{g}:d\in E
		\right\}.$
	Then $\mu_{b,E}$ is spectral if and only if
	$5\mid b$ and $E+[0,g)$ tiles $\mathbb R$
	by translations from $5g\mathbb Z$, that is,
	\begin{equation}\label{eq:original-five-digit-tiling}
		\mathbb R
		=(E+[0,g))\oplus5g\mathbb Z.
	\end{equation}
\end{coro}
\begin{proof}
	By the affine invariance of spectrality and
	Theorem~\ref{thm:main}, $\mu_{b,E}$ is spectral
	if and only if $5\mid b$ and $D$ is a complete
	residue system modulo $5\mathbb Z$.
	Since $E=d_0+gD$, we have
	$E+[0,g)=d_0+g(D+[0,1))$.
	Thus \eqref{eq:five-digit-tiling} is equivalent to
	\eqref{eq:original-five-digit-tiling}.
	This completes the proof.
\end{proof}

\subsection{Examples of mask zeros and spectrality}

The following examples illustrate different types of mask zeros,
including purely rational zeros arising from different
cyclotomic factors, purely irrational zeros, and mixtures
of rational and irrational zeros.
They also illustrate rational Hadamard compatibility
and the role of normalization.
In each case, the specified zero set is complete.

\begin{exam}\label{ex:progression}
	Let $E=d_0+g\{0,1,2,3,4\}$, where $d_0\in\mathbb Z$
	and $g\ge1$ is an integer, and let $b\ge2$ be an integer.
	Then
	$\mathcal Z(m_E)=
		\left\{\frac{k}{5g}:k\in\mathbb Z,\ 5\nmid k\right\}.$
	By the affine invariance of spectrality and
	Theorem~\ref{thm:main}, $\mu_{b,E}$ is spectral
	if and only if $5\mid b$.
	Let $C=\frac{b}{5g}\{0,1,2,3,4\}$.
	Then $(b,E,C)$ is a rational Hadamard triple for every
	integer $b\ge2$.
	Thus this example illustrates that the existence of
	a rational Hadamard triple alone does not imply
	spectrality when $5\nmid b$.
\end{exam}

\begin{exam}\label{ex:mixed-rational}
	Let $D=\{0,2,3,4,6\}$. We have
	\begin{equation}\label{eq:Phi5Phi6}
		P_D(z)=1+z^2+z^3+z^4+z^6
		=(1+z+z^2+z^3+z^4)(1-z+z^2)
		=\Phi_5(z)\Phi_6(z).
	\end{equation}
	Then
	$$\mathcal Z(m_D)
		=\left\{\frac{k}{5}:k\in\mathbb Z,\ 5\nmid k\right\}
		\cup\left(\frac{1}{6}+\mathbb Z\right)
		\cup\left(-\frac{1}{6}+\mathbb Z\right).$$
	Consequently,
	$$\mathcal Z(\widehat{\mu_{b,D}})
		=\bigcup\limits_{j\ge1}b^j
		\left[
			\left\{\frac{k}{5}:k\in\mathbb Z,\ 5\nmid k\right\}
			\cup\left(\frac{1}{6}+\mathbb Z\right)
			\cup\left(-\frac{1}{6}+\mathbb Z\right)
			\right].$$
	The digit set $D$ is a complete residue system modulo
	$5\mathbb Z$, so $\mu_{b,D}$ is spectral exactly for
	integer dilations divisible by $5$.
	For instance, $\mu_{10,D}$ is spectral, whereas
	$\mu_{6,D}$ is not, despite the existence of a rational
	Hadamard triple at $b=6$.
\end{exam}

\begin{exam}\label{ex:only-irrational}
	Let $D=\{0,1,3,5,6\}$.
	This digit set was considered by An, He and Lai
	\cite[Example~5.2]{AnHeLai}.
	Then the following statements hold.
	\begin{enumerate}[(1)]
		\item The complete real zero set of $m_D$ is
		      \begin{equation}\label{eq:only-irrational-mask}
			      \mathcal Z(m_D)
			      =(\eta_++\mathbb Z)
			      \cup(-\eta_++\mathbb Z)
			      \cup(\eta_-+\mathbb Z)
			      \cup(-\eta_-+\mathbb Z),
		      \end{equation}
		      where $\eta_+\in\left(0,\frac{1}{4}\right)$
		      and $\eta_-\in\left(\frac{1}{4},\frac{1}{2}\right)$
		      are the unique solutions of
		      $1+2\cos(4\pi\eta)+2\cos(6\pi\eta)=0$
		      in the respective intervals, and both are
		      irrational.

		\item $\mu_{b,D}$ admits no infinite orthogonal set
		      of exponential functions for any integer $b\ge2$.
	\end{enumerate}
\end{exam}

\begin{proof}
	It is obvious that $P_D(z)=1+z+z^3+z^5+z^6.$
	Pairing the terms corresponding to the digits $0,6$
	and $1,5$, we obtain
	$m_D(\xi)=\frac{1}{5}e^{-6\pi i\xi}
		\left(1+2\cos(4\pi\xi)+2\cos(6\pi\xi)\right).$
	Using the identities
	$\cos(2\theta)=2\cos^2\theta-1$ and
	$\cos(3\theta)=4\cos^3\theta-3\cos\theta$,
	we may write
	$$m_D(\xi)=\frac{1}{5}e^{-6\pi i\xi}
		Q(\cos(2\pi\xi)),$$
	where $Q(x)=8x^3+4x^2-6x-1$.
	Since
	$$Q(-2)=-37,\quad Q(-1)=1,\quad
		Q(0)=-1,\quad Q(1)=5,$$
	the intermediate value theorem shows that $Q$ has
	a root in each of $(-2,-1)$, $(-1,0)$, and $(0,1)$.
	As $\deg Q=3$, these are all its roots.
	Hence $Q$ has exactly two roots in $[-1,1]$.
	Since $\cos(2\pi\xi)$ is strictly decreasing on
	$\left(0,\frac{1}{2}\right)$, there exist unique numbers
	$\eta_+\in\left(0,\frac{1}{4}\right)$ and
	$\eta_-\in\left(\frac{1}{4},\frac{1}{2}\right)$
	such that $m_D(\eta_+)=m_D(\eta_-)=0$.
	The evenness and $1$-periodicity of
	$Q(\cos(2\pi\xi))$ then give
	\eqref{eq:only-irrational-mask}.

	We next show that $\mathcal R_D=\varnothing$ by
	contradiction.
	Suppose that $\mathcal R_D\ne\varnothing$ and choose
	$q\in\mathcal R_D$.
	Since $D\equiv\{0,1,3\}\pmod{5\mathbb Z}$,
	by Proposition~\ref{prop:rational-test}, we know that
	$q\ne5$, $6\mid q$, and $D$ admits a partition into
	a pair and a triple satisfying
	\eqref{eq:pair-congruence}.
	Since $\frac{q}{3}$ is even, all three digits in
	the triple must have the same parity.
	As $D$ contains exactly three odd digits, the partition
	must be $\{0,6\}\sqcup\{1,3,5\}$.
	By \eqref{eq:pair-congruence}, we also have
	$6\equiv\frac{q}{2}\pmod{q\mathbb Z}$, which,
	together with $6\mid q$, forces $q=12$.
	However, the triple condition would then require
	$$\{1,3,5\}\equiv\{w,w+4,w+8\}
		\pmod{12\mathbb Z}$$
	for some integer $w$, which is impossible since
	$3-1=2$.
	Hence $\mathcal R_D=\varnothing$.
	Consequently, $\eta_+,\eta_-\notin\mathbb Q$,
	which completes the proof of \textup{(1)}.
	Assertion \textup{(2)} follows directly from
	Theorem~\ref{lem:nonempty-rational-zero}.
\end{proof}

\begin{exam}\label{ex:spectral-irrational}
	Let $D=\{0,6,7,8,14\}$ and  $b\geq2$ be a positive integer.
	Then the following statements hold.
	\begin{enumerate}[(1)]
		\item The measure $\mu_{b,D}$ is spectral
		      if and only if $5\mid b$.

		\item The complete real zero set of $m_D$ is
		      \begin{equation}
			      \label{eq:spectral-irrational-mask-zeros}
			      \mathcal Z(m_D)
			      =\left\{
			      \frac{k}{5}:
			      k\in\mathbb Z,\ 5\nmid k
			      \right\}
			      \cup
			      \bigcup_{j=1}^{3}
			      \left[
				      (\theta_j+\mathbb Z)
				      \cup(-\theta_j+\mathbb Z)
				      \right],
		      \end{equation}
		      where $\theta_1,\theta_2,\theta_3$ are
		      distinct irrational numbers in
		      $\left(0,\frac{1}{2}\right)$.
	\end{enumerate}
\end{exam}

\begin{proof}
	\textup{(1)}
	Since $\gcd(D)=1$ and
	$D\equiv\{0,1,2,3,4\}\pmod{5\mathbb Z}$,
	the assertion follows directly from
	Theorem~\ref{thm:main}.

	\textup{(2)}
	Let $z=e^{-2\pi i\xi}$ and
	$y=z+z^{-1}=2\cos(2\pi\xi)$.
	For the mask polynomial
	$P_D(z)=1+z^6+z^7+z^8+z^{14}$, we have
	$$\begin{aligned}
			z^{-7}P_D(z)
			 & =z^{-7}+z^{-1}+1+z+z^7              \\
			 & =y^7-7y^5+14y^3-6y+1                \\
			 & =(y^2+y-1)(y^5-y^4-5y^3+4y^2+5y-1).
		\end{aligned}$$
	Since $y^2+y-1=z^{-2}\Phi_5(z)$,
	the quadratic factor gives precisely the zeros
	\begin{equation}\label{eq5.7}
		\xi\equiv\frac{1}{5},\frac{2}{5},
		\frac{3}{5},\frac{4}{5}
		\pmod{\mathbb Z}.
	\end{equation}

	Let $G(y)=y^5-y^4-5y^3+4y^2+5y-1$.
	We now determine the real roots of $G(y)$.
	Direct calculation gives
	$$G(-2)=-3,\quad G(-1)=1,\quad
		G(0)=-1,\quad G(1)=3.$$
	By the intermediate value theorem, $G(y)$ has
	at least one real root in each of
	$$(-2,-1),\quad(-1,0),\quad(0,1).$$
	On the other hand,
	$$G(1-t)=-t^5+4t^4-t^3-7t^2+t+3.$$
	The sequence of signs of its coefficients is
	$(-,+,-,-,+,+)$, which has exactly three sign
	changes.
	By Descartes' rule of signs, $G(1-t)$ has at most
	three positive real roots, counted with multiplicities.
	Thus $G(y)$ has exactly three real roots in
	$(-\infty,1)$.
	Moreover, the identity
	$$G(1+t)
		=t(t^2+2t-2)^2+(t-1)^2(t+3)>0,
		\qquad t\ge0,$$
	shows that $G(y)$ has no real roots in $[1,\infty)$.
	Consequently, $G(y)$ has exactly three real roots,
	one in each of the stated intervals.

	Let $\alpha_1\in (-2,-1)$, $\alpha_2\in(-1,0)$, $\alpha_3\in(0,1)$ be the real roots
	of $G(y)$ and define
	$$\theta_j=\frac{1}{2\pi}
		\arccos\left(\frac{\alpha_j}{2}\right),
		\qquad j=1,2,3.$$
	It is obvious that $\theta_1,\theta_2,\theta_3\in (0,\frac{1}{2})$. We next prove that $\theta_1,\theta_2,\theta_3$ are irrational.
	By Proposition~\ref{prop:rational-test}\textup{(1)},
	we have $5\in\mathcal R_D$. Suppose that there exists
	$q\in\mathcal R_D\setminus\{5\}$.
	Then $6\mid q$, and $D$ admits a partition into
	a pair and a triple satisfying
	\eqref{eq:pair-congruence}.
	Since $\frac{q}{3}$ is even, all three digits
	in the triple must have the same parity.
	As $7$ is the only odd digit in $D$, it must
	belong to the pair.
	By \eqref{eq:pair-congruence} and $6\mid q$,
	the two digits in the pair must be congruent
	modulo $3\mathbb Z$.
	However, none of the remaining digits
	$0,6,8,14$ is congruent to $7$ modulo
	$3\mathbb Z$, a contradiction.
	Hence $\mathcal R_D=\{5\}$.
	Furthermore, direct polynomial division gives
	$$G(y)\equiv3-y\pmod{y^2+y-1}.$$
	Thus $G(y)$ and $y^2+y-1$ have no common roots.
	Since $\mathcal R_D=\{5\}$, none of
	$\theta_1,\theta_2,\theta_3$ can be rational.
	By \eqref{eq5.7} and the definition of $\theta_j$,
	we obtain \eqref{eq:spectral-irrational-mask-zeros},
	which gives the complete real zero set of $m_D$,
	consisting of four rational and six irrational
	zeros modulo $\mathbb Z$.
	This completes the proof.
\end{proof}

\end{document}